\documentclass[a4paper,10pt]{amsart}
\usepackage[plainpages=false]{hyperref}
\usepackage{amsfonts,amssymb,mathrsfs,lscape}
\usepackage{verbatim}
\usepackage{amsmath}
\usepackage{amsthm}

\newcommand{\Hilb}{\operatorname{Hilb}}

\newcommand{\tr}{\operatorname{tr}}

\renewcommand{\epsilon}{\varepsilon}

\newcommand{\kahler}{K\"ahler }

\newcommand{\PP}{{\mathbb P}}

\newcommand{\C}{{\mathbb C}}

\newcommand{\CP}{\C\PP}

\newcommand{\U}{{\rm U}}

\newcommand{\FS}{{{\operatorname{FS}}}}

\renewcommand{\phi}{\varphi}

\newcommand{\acal}{\mathcal{A}}
\newcommand{\bcal}{\mathcal{B}}

\newcommand{\ecal}{\mathcal{E}}
\newcommand{\fcal}{\mathcal{F}}

\newcommand{\hcal}{\mathcal{H}}

\newcommand{\ocal}{\mathcal{O}}

\newcommand{\ucal}{\mathcal{U}}

\newtheorem{thm}{{Theorem}}[section]

\newtheorem{lemma}[thm]{{Lemma}}
\newtheorem{proposition}[thm]{{Proposition}}

\newtheorem{conjecture}[thm]{Conjecture}

\newcommand{\Ran}{\operatorname{Ran}}

\theoremstyle{definition}

\numberwithin{equation}{section}

\def \C {\mathbb C}

\def \GL {\textbf{GL}}
\title[On the image of the Hilbert map II]{On the image of the Hilbert map II}
\author{Jingzhou Sun}

\address{Department of Mathematics, Shantou University, Shantou City, Guangdong
	515063, China} \email{jzsun@stu.edu.cn}
\thanks{The author is supported by the National Natural Science Foundation of China (Grant No. 12671106).}

\date{\today}
\begin{document}
\begin{abstract}
		Given a very ample line bundle $L$ over a projective manifold, we give a complete characterization of the image of the Hilbert map, solving the conjecture in the first paper in this series. We also prove that the image of the Hilbert map is geodesically convex if and only if the manifold is $\CP^n$ and the line bundle is the hyperplane bundle.
	\end{abstract}

	\maketitle
	
	\tableofcontents
	\section{Introduction}
	
	Let $(X,L)$ be a connected polarized \kahler manifold of dimension $n\geq 1$. The space $\hcal$, consisting of all smooth Hermitian metrics on $L$ with positive curvature, is a central playground for many analytic geometers, especially for those who are interested in extremal metrics. Following the ideas of Donaldson and others on the quantization of \kahler metrics, one often considers the Hilbert map. More precisely, let $\bcal$ denote the space of Hermitian inner products on $H^0(X,L)$. The Hilbert map $\Hilb:\hcal\to \bcal$ is defined by the following formula, valid $\forall h\in \hcal$,
	$$\langle s_1,s_2 \rangle_{\Hilb(h)}=\int_X (s_1,s_2)_h \omega^n/n!,  $$
	where $\omega=\frac{i}{2}\Theta_h$. More generally, let $\bcal_k$ denote the space of Hermitian inner products on $V_k:=H^0(X,L^k)$. We have the Hilbert map $\Hilb_k:\hcal\to \bcal_k$. In the opposite direction, assume that $L^k$ is very ample, if $(s_j)_{j=1}^{N_k}$ is an orthonormal
basis for a positive definite form $H$ on $V_k$, where $N_k=\dim V_k$, the Fubini--Study
metric $h_H=\FS_k(H)$ on $L$ is determined by
\[
\sum_{j=1}^{N_k}|s_j(x)|^2_{h_H^k}=1 \qquad (x\in X).
\]
The sum is invariant under unitary changes of basis, and the sections
have no common zero. 
We write $\FS=\FS_1$.

Tian's approximation theorem~\cite[Theorem A]{Tian1990On} and the Bergman kernel expansion of
Zelditch~\cite[Theorem 1]{Zelditch2000Szego} explain how the resulting projective
metrics recover the original K\"ahler metric as $k\to\infty$.
After we multiply $\Hilb_k$ by $N_k/\int_X(\omega_h^n/n!)$, the balanced
condition becomes a fixed-point condition for the composition
with $\FS_k$~\cite{donaldson2005}. When
$\operatorname{Aut}(X,L)$ is discrete, Donaldson proved that a constant scalar curvature K\"ahler metric in $2\pi c_1(L)$ is a smooth limit of balanced metrics obtained from high powers of $L$~\cite{donaldson2001}. For a related approach to
stability via the Hilbert--Mumford criterion, see Ross and Thomas~\cite{RT2007}. 

At a fixed level, the two maps have different mapping properties.
Lempert~\cite{Lempert} proved that $\FS$,
viewed as a map to potentials, is a diffeomorphism onto its image. In \cite{sun-hilb-1}, the author proved that $\Hilb$ is in general not surjective. The constraints on the image of the Hilbert map are given by admissible pairs of sets of sections, which we now recall.  
    
    Let $s=\{s_1,\cdots,s_l\}\subset H^0(X,L)$ and $\sigma=\{\sigma_1,\cdots,\sigma_q\}\subset H^0(X,L)$ be two sets of sections. The local representations of $\{s_1,\cdots,s_l\}$ generate an ideal sheaf $I$. Let $J$ be the ideal sheaf generated by the local representations of $\{\sigma_1,\cdots,\sigma_q\}$. If $J\subset I$,
    then
\begin{equation}\label{max}
	M:=\sup_{p\in X}\frac{\sum_{i=1}^{q}|\sigma_i(p)|^2}{\sum_{i=1}^{l}|s_i(p)|^2}<\infty.
\end{equation}

If we further assume that \[M\sum_{i=1}^{l}|s_i(p)|^2-\sum_{i=1}^{q}|\sigma_i(p)|^2\neq 0, \text{ for some } p\in X,\]
then we have
\begin{equation}\label{constraints}
\sum_{i=1}^{q}|\sigma_i|^2_{\Hilb(h)}<M\sum_{i=1}^{l}|s_i|^2_{\Hilb(h)},
\end{equation}
for any $h\in \hcal$.
    
We call such pairs of sets of sections $(s,\sigma)$ admissible pairs. So admissible pairs put constraints on the image of the Hilbert map. More precisely, let $\bcal$ denote the space of Hermitian inner products on $H^0(X,L)$. Let $\acal\subset \bcal$ denote the subset defined by the inequalities (\ref{constraints}) for all admissible pairs of sets of sections. Clearly, the image of the Hilbert map is contained in $\acal$. In \cite{sun-hilb-1}, we proposed the following conjecture.
\begin{conjecture}
    The image of the Hilbert map is $\acal$.
\end{conjecture}
In this article, we prove that this conjecture is true. In fact, in order to describe the image of the Hilbert map, we only need to consider a small subset of admissible pairs. More precisely, let $s=\{s_1,\cdots,s_m\}$ be a fixed basis of $H^0(X,L)$. Let $\acal_s'\subset \bcal$ denote the subset defined by the inequalities (\ref{constraints}) for all admissible pairs of sets of sections $(s,\sigma)$ such that $\sigma$ is a basis of $H^0(X,L)$. Then we have the following theorem.
\begin{thm}\label{th-main}
    Let $L$ be a very ample line bundle over a compact complex manifold $X$. Let $\ucal$ be the image of the Hilbert map. Then we have $\ucal=\acal_s'=\acal$.
\end{thm}

On the other hand, $\bcal$ can be considered as the symmetric space \[\GL(m,\C)/\U(m),\] where $m=\dim_{\mathbb C}V_1$. There is a Riemannian metric invariant under the action of $\GL(m,\C)$ by congruence $H\mapsto SHS^*$, $S\in\GL(m,\C)$. 

Now we know that $\ucal$ is a convex open subset of $\bcal$. It is natural to ask if $\ucal$ is a geodesically convex subset of $\bcal$ with respect to the invariant metric (\ref{eq:metric}). These geodesics matter in the approximation of geodesics for the Mabuchi metric~\cite{Mabuchi}. Phong and Sturm~\cite{PhongSturm} recovered the weak geodesic from upper envelopes of Bergman geodesics.
Berndtsson~\cite{Berndtsson} established a uniform approximation estimate
for smooth endpoint data. Chen and Sun~\cite{ChenSun}
proved convergence of suitably rescaled distances between Hilbert forms. Darvas, Lu, and Rubinstein~\cite{DLR} obtained
quantization of distances and geodesics for finite-energy potentials using a Hilbert map with a fixed reference volume. Finski~\cite{FinSecRing} also studied the geodesics connecting points in the image of the Hilbert map.
Our next result shows that $\ucal$ is rarely geodesically convex. 

\begin{thm}\label{thm:geodesic}
	Let $L$ be a very ample line bundle over a compact complex manifold $X$. Let $V=H^0(X,L)$ and let $\Phi:X\to \PP(V^*)$ be the Kodaira embedding.
The following conditions are equivalent.
\begin{enumerate}
\setlength{\itemsep}{0pt}\setlength{\parskip}{0pt}
\item $\ucal$ is geodesically convex in $\bcal$.
\item $\Hilb$ is surjective.
\item $\Phi(X)=\PP(V^*)$.
\item $(X,L)\simeq(\PP^n,\mathcal O(1))$ as a polarized manifold.
\end{enumerate}
\end{thm}

We talk a little bit about the proofs. For Theorem~\ref{th-main}, since we clearly have $\ucal\subset \acal\subset \acal_s'$, we only need to prove that $\acal_s'\subset \ucal$. The main strategy of the proof is to use the convexity of the image of the Hilbert map, which was proved in Theorem~1.2 of \cite{sun-hilb-1}. For Theorem \ref{thm:geodesic}, the equivalence of (2), (3), and (4) is not hard. So we focus on proving that if $\ucal$ is geodesically convex, then $\Hilb$ is surjective. We prove this by contradiction. Let $G_t(A,H)$ be the geodesic connecting $A$ and $H$. Then we can show that if $\Phi$ is not surjective, there exists some $t_0\in(0,1)$ such that $G_{t_0}$ is outside the image of the Hilbert map.

	\textbf{The structure of this article is as follows.} In Section~\ref{sec-2}, we prove Theorem \ref{th-main}. Then, in Section~\ref{sec-3}, we prove Theorem \ref{thm:geodesic}.

	\
	
  \textbf{Declaration.} The author is solely responsible for all mathematical ideas, definitions, proofs, examples, and conclusions in this paper. During the preparation of this work, the author used ChatGPT solely to improve grammar, spelling, and prose clarity on author-written text. After using this tool, the author reviewed and edited the resulting text as needed and takes full responsibility for the final content of the manuscript.
\section{Proof of Theorem \ref{th-main}}\label{sec-2}
\subsection{Setting up}
We first recall some notation and results from \cite{sun-hilb-1}.
Let $\ecal$ be the space of Hermitian forms on $H^0(X,L)$. 
For a family $t=(t_1,\ldots,t_l)$ of sections in $H^0(X,L)$, put
\[
 T_t(H):=\sum_{j=1}^l H(t_j,t_j),\qquad H\in \ecal .
\]
Fix a smooth Hermitian
metric $h_0$ on $L$. At each $p\in X$, the evaluation form
\[
P_p(u,v):=\bigl(u(p),v(p)\bigr)_{h_{0}} ,\qquad u,v\in H^0(X,L)
\] is contained in $\bar{\bcal}\subset \ecal$.
So $T_t(P_p)=\sum_{j=1}^l |t_j(p)|_{h_0}^2 $.
Let $\fcal\subset \fcal$ denote the closure of the subset consisting of linear combinations of the form $$\sum_{i=1}^{q}a_iP_{x_i}, q<+\infty, x_i\in X, a_i>0.$$ 
It is not hard to see that $\fcal$ actually does not depend on the choice of $h_0$. We have the following three theorems from \cite{sun-hilb-1}.
\begin{thm}\label{thm-1-2}
	The image of $\Hilb$ is a convex open subset of $\bcal$.
\end{thm}
So the image $\ucal$ of the Hilbert map is a convex open cone.
\begin{thm}\label{theo-points}
	The closure of the image of the Hilbert map in $\ecal$ is $\fcal$.
\end{thm}	
So we have $\ucal= \fcal^o$, the interior of $\fcal$. 
Let $V\subset H^0(X,L)$ be a subspace that generates $L$. Let $\bcal_V$ denote the space of Hermitian inner products on $V$. Composing the Hilbert map with the restriction map gives
 $$\Hilb_V: \hcal\to \bcal_V.$$
\begin{thm}\label{thm-mini}
	Let $V\subset H^0(X,L)$ be a subspace that generates $L$ and is minimal in the sense that no proper subspace of $V$ generates $L$. Then $\Hilb_V$ is surjective.	
	\end{thm}

\subsection{Proof}
Fix $H\in \bcal\setminus \ucal$. By the convexity of $\ucal$, there is a nonzero real linear functional $\ell\in \ecal^*$ so that
\[
 \ell(H)\le\ell(K)\qquad(\forall K\in \ucal).
\]
Since $0\in\bar{\ucal}$, we have $\ell(H)\le0$. For each $K\in \ucal$, assume
$\ell(K)<0$. Since $\ell(H)\le\ell(aK)$ for $a>0$, letting $a\to +\infty$ would force the right side to tend to $-\infty$. Hence $\ell(K)\ge0$.  
By continuity, $\ell$ is nonnegative on $\fcal=\overline \ucal$. In particular,
\[
  \ell(P_x)\ge0\quad(x\in X).
\]
\

In the following, let $s=\{s_1,\cdots,s_m\}$ be a \emph{fixed basis} of $H^0(X,L)$. 
Then $\ecal$ can be identified with the real vector space of $m\times m$ definite Hermitian matrices. Then $\Hilb(h)$ is a Hermitian matrix with entries
$$(\Hilb(h))_{ij}=\int_X (s_i,s_j)_h \omega^n/n!.$$

Thus $T_s(P_x)>0$
everywhere. We also have $T_s(H)>0$ by positive definiteness.

For each $K\in \ecal$, let $G_K$ be the corresponding Hermitian matrix, so
$K(v,v)=z^*G_Kz$ for the coordinate column $z$ of $v$ with respect to the basis $s$, and $T_s(K)=\tr G_K$.
Since the trace pairing $(K_1,K_2)\to \tr(K_1K_2)$ on Hermitian matrices is nondegenerate, there is a unique Hermitian matrix $D$ such that
$\ell(K)=\tr(DG_K)$.

Let $\lambda_{\max}(D)$ be the largest eigenvalue of $D$.
Let $c>\max\{0,\lambda_{\max}(D)\}$. Then $cI-D$ is positive
definite. Let $u_1,\ldots,u_m$ be an orthonormal eigenbasis for $cI-D$
with eigenvalues $\lambda_1,\ldots,\lambda_m>0$. Let $\sigma_j\in H^0(X,L)$ be the section with coordinate vector $z_j=\sqrt{\lambda_j}\,u_j$ in the basis $s$. Therefore, by the spectral theorem for Hermitian matrices, for every $K\in \ecal$, we have
\begin{align*}
 T_\sigma(K)&=\sum_{j=1}^m z_j^*G_Kz_j
 =\tr\!\left(G_K\sum_{j=1}^m z_jz_j^*\right)\\
 &=\tr\bigl(G_K(cI-D)\bigr)=cT_s(K)-\ell(K).
\end{align*}
Let \[
 r(x)=\frac{T_\sigma(P_x)}{T_s(P_x)}
     =c-\frac{\ell(P_x)}{T_s(P_x)} ,\quad x\in X.
\] Let $M_\sigma$ be the constant defined by the pair $(s,\sigma)$, as in (\ref{max}).
Since $T_s	(P_x)>0$, \[M_\sigma=\max_{x\in X}\frac{T_\sigma(P_x)}{T_s(P_x)}\leq c. \]
The equality $M_\sigma=c$ occurs if $\ell(P_x)=0$ somewhere.
\begin{proposition}
	$(s,\sigma)$ is an admissible pair.
\end{proposition}
\begin{proof}
	Suppose $r(x)\equiv r_0$ were constant. Then $\ell(P_x)=(c-r_0)T_s(P_x)$ for all $x$. By linearity, this equality extends to all finite linear combinations of the forms $P_x$ and, by continuity, to all of $\fcal$. Since $\ucal\subset \fcal$ and $\ucal$ is open in $\ecal$, we have $\ell(K)=(c-r_0)T_s(K)$ for all $K\in \ecal$. Since $\ell\ne0$, we have $c-r_0>0$. Thus $\ell(H)=(c-r_0)T_s(H)>0$. This contradicts the earlier conclusion that
$\ell(H)\le0$.

Thus $r$ is nonconstant, and $(s,\sigma)$ is an admissible pair.
\end{proof}
Since
\begin{align*}
 M_\sigma T_s(H)-T_\sigma(H)
 &=M_\sigma T_s(H)-\bigl(cT_s(H)-\ell(H)\bigr)\\
 &=(M_\sigma-c)T_s(H)+\ell(H)\le0,
\end{align*}
$H$ violates the inequality defined by the admissible pair $(s,\sigma)$. That is, $H\notin \acal_s'$. We have finished the proof of $\acal_s'\subset \ucal$ and hence the proof of Theorem \ref{th-main}.

\section{Geodesic convexity of the Hilbert image}\label{sec-3}

\subsection{Background and preparations}
\subsubsection{Additive structure}
Since $\ucal$ is a cone, scaling the midpoint of any two elements by $2$ gives $\ucal+\ucal\subset \ucal$.
For $D\in \fcal$, take $D_j\in \ucal$ with $D_j\to D$. If $K\in \ucal$, openness of $\ucal$
gives $K+D-D_j\in \ucal$ for large $j$. So $K+D=(K+D-D_j)+D_j\in \ucal$. That is, \begin{equation}\label{eq-addition}
	\fcal+\ucal\subset \ucal.	
\end{equation}

\subsubsection{Geodesic equation} Recall that $V=H^0(X,L)$,
$m=\dim_{\mathbb C}V$, and $\ecal=\operatorname{Herm}(V)$. Given a basis $s$ of $V$, we identify $\ecal$ with the space of $m\times m$ Hermitian matrices. As $\bcal$ is open in $\ecal$, its real tangent space at $H\in\bcal$ can be identified with $\ecal$. 
The invariant metric is defined as follows. For $D_1,D_2\in T_H\bcal\simeq \ecal$, we have
\begin{equation}\label{eq:metric}
 \langle D_1,D_2\rangle_H=\tr(H^{-1}D_1H^{-1}D_2).
\end{equation}
An invertible matrix $S$ acts on $\bcal$ by $K\mapsto SKS^*$, corresponding to the change of basis $s_i'=\sum_j S_{ij}s_j$.
 The invariance of the metric on $\bcal$ means that for $S\in\GL(m,\C)$, 
$\langle SD_1S^*,SD_2S^*\rangle_{SHS^*}=\langle D_1,D_2\rangle_H$.

For $A,B\in \bcal$, the invariant geodesic has the following form~\cite[Chapter 6]{Bhatia}
\begin{align*}
 G_t(A,B)&=A^{1/2}(A^{-1/2}BA^{-1/2})^t A^{1/2},\qquad 0\le t\le1.
\end{align*}
With this metric, $\bcal$ is complete and has nonpositive sectional curvature~\cite[Chapter 6]{Bhatia}.
\begin{proposition}[Upper bound]\label{prop-upper-bound}
	For $P,Q\in\bcal$, $0\neq w\in \C^m$, and $0\le t\le1$, we have 
\begin{equation}
	w^*G_t(P,Q)w\leq \left(w^*Pw\right)^{1-t}\left(w^*Qw\right)^t.
\end{equation}
\end{proposition}
\begin{proof}
Set $Z=P^{-1/2}QP^{-1/2}>0$ and $y=P^{1/2}w\ne0$. Choose an orthonormal
eigenbasis $u_i$ for $Z$, with eigenvalues $\lambda_i>0$. Let
$c_i=|u_i^*y|^2/\|y\|^2$. Then, since $|u_i^*y|^2=y^*u_iu_i^*y$ and $\sum_{i=1}^{m}u_iu_i^*=I$, we have $\sum_{i=1}^{m} c_i=1$.

Put $\mu=\sum_i c_i\lambda_i$. Then, by the spectral theorem for Hermitian matrices, $\mu=y^*Zy/\|y\|^2>0$. The function $r^t$ on $r>0$
has the second derivative $t(t-1)r^{t-2}\le0$. So $r^t$ is concave. Hence, Jensen's inequality gives \begin{equation*}
	\sum_i c_i\lambda_i^t\leq\mu^t.
\end{equation*}
Therefore,
\begin{align*}
 w^*G_t(P,Q)w&=y^*Z^t y=\sum_{i=1}^{m}\lambda^t_i y^*u_iu_i^*y=\sum_{i=1}^{m}\lambda^t_i|u_i^*y|^2\\
 &=\sum_{i=1}^{m}\lambda^t_i c_i\|y\|^2\leq \mu^t\|y\|^2= \|y\|^2(\frac{y^*Zy}{\|y\|^2})^t\\
 &= \|y\|^{2(1-t)}(y^*Zy)^t .
\end{align*}
Since $\|y\|^2=w^*Pw$ and $y^*Zy=w^*Qw$, this proves the proposition.	
\end{proof}
 \begin{proposition}[Lower bound]\label{prop-lower-bound}
If, for some unit vector $e\in \C^m$ and constants $c,c'>0$, we have $P\ge c\,ee^*$ and $Q\ge c'ee^*$, then, for all $0\le t\le1$, we have
	\begin{equation}
		e^*G_t(P,Q)e\ge c^{1-t}(c')^t.           
	\end{equation}

 \end{proposition}
 \begin{proof}
Let $u=P^{-1}e$. Then $u^*Pu\ge cu^*ee^*u$ gives
$e^*P^{-1}e\ge c(e^*P^{-1}e)^2$. Hence, $e^*P^{-1}e\le1/c$. Similarly, $e^*Q^{-1}e\le1/c'$. 
	Inverting the defining product gives
\[
 G_t(P,Q)^{-1}=P^{-1/2}(P^{1/2}Q^{-1}P^{1/2})^tP^{-1/2}=G_t(P^{-1},Q^{-1}).
\]
By the upper bound proposition, we have
\[
 e^*G_t(P^{-1},Q^{-1})e\le (e^*P^{-1}e)^{1-t}(e^*Q^{-1}e)^t\le c^{-(1-t)}(c')^{-t}.
\]
That is, $e^*G_t^{-1}e\le c^{-(1-t)}(c')^{-t}$, where we write $G_t=G_t(P,Q)$ for simplicity. By the Cauchy--Schwarz inequality,
\begin{align*}
	 1&=((G_t^{1/2}e)^*G_t^{-1/2}e)^2\le (G_t^{1/2}e)^*(G_t^{1/2}e)(G_t^{-1/2}e)^*(G_t^{-1/2}e)\\
 &= (e^*G_te)(e^*G_t^{-1}e).
\end{align*}
Therefore, $e^*G_te\ge (e^*G_t^{-1}e)^{-1}\ge c^{1-t}(c')^t$.
 \end{proof}
\subsection{When the Kodaira embedding is not surjective}

\subsubsection{Choose two endpoints}
It is well known that the image of the Kodaira embedding $\Phi:X\to \PP(V^*)$ is not contained in a proper linear subspace of $\PP(V^*)$. In other words, the linear span of $\Phi(X)$ is $\PP(V^*)$. Equivalently, if for each $x\in X$ we choose a vector $v_x\in V^*$ such that $\Phi(x)=[v_x]\in\PP(V^*)$, then the linear span of $\{v_x\}_{x\in X}$ is $V^*$. 

\begin{lemma}
	Suppose $Y=\Phi(X)$ is a proper subset of $\PP(V^*)$. There are two subspaces $M,N\subset V^*$ such that
\begin{equation}
	\dim M=2,\quad \dim N=m-1,\quad M+N=V^*,\quad
 \dim(M\cap N)=1,\quad [M\cap N]\notin Y.   
\end{equation}
Here $[M\cap N]$ means the point represented by the one-dimensional intersection. Moreover, we can choose $M$ and $N$ so that $\PP(M)$ and $\PP(N)$ are spanned by $\PP(M)\cap Y$ and $\PP(N)\cap Y$, respectively.
\end{lemma}

\begin{proof}
	Since $Y$ is not contained in a proper linear subspace of $\PP(V^*)$, there exists a projective line through two different points of $Y$ that is not
contained in $Y$. Let $M$ be the corresponding two-dimensional subspace of $V^*$. So $Z:=Y\cap \PP(M)$ is finite. So there is a hyperplane $N\subset V^*$ such that $\PP(N)\cap Z=\emptyset$ and $\PP(N)\cap Y$ spans $\PP(N)$. Clearly, $M$ and $N$ then satisfy the conditions of the lemma.

\end{proof}

Choose $x_1,x_2\in X$ such that $\Phi(x_1),\Phi(x_2)\in \PP(M)$ and $\Phi(x_1)\ne\Phi(x_2)$. 
Let $A_0=\Phi(x_1)+\Phi(x_2)$. 
Similarly, let $B_0$ be the sum
of the forms $P_{x_i}$, $3\leq i\leq m+1$, such that the $m-1$ points $\Phi(x_i)$ span $\PP(N)\cap Y$. Let $D_0=A_0+B_0$. Then we claim that $D_0\in \bcal$. Indeed, it suffices to show that if a section $s\in V$ vanishes at all $x_i$, $1\le i\le m+1$, then $s=0$. But this follows from the fact that the points $\Phi(x_i)$, $1\le i\le m+1$, span $\PP(V^*)$.

The map $v\mapsto A_0(\cdot,v)\in V^*$ for $v\in V$ defines a linear map from $V$ to $V^*$. Its range is the span of $\Phi(x_1)$ and $\Phi(x_2)$, which is $M$. Similarly, the range of the map $v\mapsto B_0(\cdot,v)$ is $N$. So we have 
\begin{equation}
	\Ran A_0=M\qquad \Ran B_0=N. 
\end{equation}

Given any basis $s=(s_1,\ldots,s_m)$ of $V^*$, let $[A_0]_s$, $[B_0]_s$ and $[D_0]_s$ be the matrices of the corresponding Hermitian forms. $V$ and $V^*$ are then identified with $\C^m$. By abuse of notation, we still use $M$ and $N$ for the corresponding subspaces of $\C^m$. Let $S=[D_0]_s^{-1/2}$. Then, in the new basis $s'=(s_1',\ldots,s_m')$ with $s_i'=\sum_j S_{ij}s_j$, we have $[D_0]_{s'}=I$. Since there exists a unitary matrix $U$ such that $[A_0]_{s'}=U^*\operatorname{diag}(a_1,\ldots,a_m)U$ with $0\le a_j\le 1$, we have $[B_0]_{s'}=I-[A_0]_{s'}=U^*\operatorname{diag}(1-a_1,\ldots,1-a_m)U$. That is, in the new basis $s''=Us'^t$, \[[A_0]_{s''}=\operatorname{diag}(a_1,\ldots,a_m)\qquad [B_0]_{s''}=\operatorname{diag}(1-a_1,\ldots,1-a_m).\]
From now on, we will always use the basis $s''$ and denote it by $s$ for simplicity. By abuse of notation, we will still use $A_0$, $B_0$ and $D_0$ for the corresponding Hermitian matrices in the new basis $s$.
\begin{proposition}\label{prop-a-b-e}
	We can reorder the basis $s''$ so that $a_1\in (0,1)$ and $a_j\in \{0,1\}$ for $j\ge 2$. In particular, $\Ran A_0\cap \Ran B_0=\C e_1$, where $e_1=(1,0,\ldots,0)^t$ is the first coordinate vector. Moreover, $[e_1]\notin Y$.
\end{proposition}
\begin{proof}
	If $a_i\neq 0$, then $a_ie_i=A_0e_i\in \Ran A_0$. And if $a_i\neq 1$, then $(1-a_i)e_i=B_0e_i\in \Ran B_0$. So if $a_i\in (0,1)$, then $e_i\in \Ran A_0\cap \Ran B_0$. Since $\dim(\Ran A_0\cap \Ran B_0)=1$, there is at most one $i$ such that $a_i\in (0,1)$. Assume that none of the entries $a_i$ lie in $(0,1)$. Then, since $\dim\Ran A_0=2$, there are exactly two indices $i$ such that $a_i=1$. Then $\dim\Ran B_0=m-2$, a contradiction. So there is exactly one $i$ such that $a_i\in (0,1)$.
	
	We can reorder the basis so that $i=1$. Then we have $\Ran A_0\cap \Ran B_0=\C e_1$. So $[e_1]\notin Y$.
\end{proof}
\subsubsection{A constraint}
In the basis $s$ chosen above, we define, for $H\in \ecal$, \[p(H)=H_{11}, \quad q(H)=\sum_{i=2}^{m}H_{ii}.\]
\begin{lemma}\label{lem-b}
	There exists $b>0$ such that $q(H)\geq bp(H)$ for all $H\in \fcal$.
\end{lemma}
\begin{proof}
	
	For $x\in X$, we have $P_x\geq 0$ and $P_x\neq 0$, so $\tr P_x>0$. By Proposition \ref{prop-a-b-e}, $[e_1]\notin Y$, so we have $q(P_x)>0$. Since $X$ is compact, the continuous function $q(P_x)/\tr(P_x)$ achieves a positive minimum $b$ over $X$. Thus $q(P_x)\geq bp(P_x)$ for all $x\in X$. Since both sides are linear in $P_x$, the same inequality holds for all finite positive sums of the forms $P_x$. By continuity, the same inequality holds for all $H\in \fcal$.
\end{proof}

\subsubsection{Proof that (1) implies (3)}
Choose $H\in \ucal$ so that its largest eigenvalue satisfies $\lambda_{\max}(H)=1$. Then $0<H\le I$. For $0<\varepsilon\le1$, the addition property \eqref{eq-addition} gives
\[
 A_\varepsilon=A_0+\varepsilon H\in \ucal,\qquad
 B_\varepsilon=B_0+\varepsilon H\in \ucal .
\]
We make no commutation assumption on $R$. Write
$G(t)=G_t(A_\varepsilon,B_\varepsilon)$, $s=\min\{t,1-t\}$ and
$\gamma=\min\{a_1,1-a_1\}>0$. Here $a_1$ is the first diagonal entry of $A_0$ as in Proposition \ref{prop-a-b-e}. So we have $A_\varepsilon\ge a_1 e_1e_1^*$ and
$B_\varepsilon\ge(1-a_1)e_1e_1^*$. Proposition~\ref{prop-lower-bound} yields \[p(G(t))\ge a_1^{1-t}(1-a_1)^t\ge \gamma. \]
For $j\ge2$, we have $0<H_{jj}\le1$, so Proposition~\ref{prop-upper-bound} yields
\[
 G_{jj}(t)\le
 \begin{cases}
 \varepsilon^{1-t}(1+\varepsilon)^t,&a_j=0,\\
 (1+\varepsilon)^{1-t}\varepsilon^t,&a_j=1.
 \end{cases}
\]
Both quantities on the right-hand side are at most $2\varepsilon^s$, since $1+\varepsilon\le2$
and both exponents of $\varepsilon$ are at least $s$. Therefore, \[q(G(t))\le 2(m-1)\varepsilon^s. \]
 If $G(t)\in\fcal$,
Lemma~\ref{lem-b} would imply
\[
 b\gamma\le b\,p(G(t))\le q(G(t))\le2(m-1)\varepsilon^s.
\]
At $t=1/2$, this is impossible for
$0<\varepsilon<\min\{1,(b\gamma/(2(m-1)))^2\}$.
This shows that if $\Phi(X)\subsetneq \PP(V^*)$, then $\ucal$ is not geodesically convex in $\bcal$. So we have proved that (1) implies (3) in Theorem \ref{thm:geodesic}.

\subsection{Other directions}
$(2)\Rightarrow (1)$ and $(4)\Rightarrow (3)$ are obvious. Suppose $\Phi(X)=\PP(V^*)$. Then, since $\Phi$ is an embedding and $\Phi^*(\ocal(1))=L$, we have (4). We are left with $(3)\Rightarrow (2)$. If $\Phi(X)=\PP(V^*)$, then the conical span of $\{P_x\}_{x\in X}$ (linear combinations of the form $\sum_{i=1}^{N}a_iP_{x_i}$ with $a_i>0$) is the conical span of $\{P_x\}_{x\in \PP(V^*)}$, whose closure, by Theorem \ref{thm-mini}, is $\bar{\bcal}$. So $\ucal=\fcal^{\text{int}}=\bcal$. This shows that (3) implies (2). We have finished the proof of Theorem \ref{thm:geodesic}.

\bibliographystyle{plain}

\bibliography{references}

\begin{thebibliography}{10}

\bibitem{Berndtsson}
Bo~Berndtsson.
\newblock Probability measures associated to geodesics in the space of {K{\"a}hler} metrics.
\newblock In {\em Algebraic and Analytic Microlocal Analysis}, volume 269 of {\em Springer Proceedings in Mathematics \& Statistics}, pages 395--419. Springer, Cham, 2018.

\bibitem{Bhatia}
Rajendra Bhatia.
\newblock {\em Positive Definite Matrices}.
\newblock Princeton Series in Applied Mathematics. Princeton University Press, Princeton, NJ, 2007.

\bibitem{ChenSun}
Xiuxiong Chen and Song Sun.
\newblock Space of {K{\"a}hler} metrics ({V})---{K{\"a}hler} quantization.
\newblock In {\em Metric and Differential Geometry}, volume 297 of {\em Progress in Mathematics}, pages 19--41. Birkh{\"a}user, Basel, 2012.

\bibitem{DLR}
Tam{\'a}s Darvas, Chinh~H. Lu, and Yanir~A. Rubinstein.
\newblock Quantization in geometric pluripotential theory.
\newblock {\em Communications on Pure and Applied Mathematics}, 73(5):1100--1138, 2020.

\bibitem{donaldson2001}
Simon Donaldson.
\newblock {Scalar curvature and projective embeddings, {I}}.
\newblock {\em Journal of Differential Geometry}, 59(3):479--522, 2001.

\bibitem{donaldson2005}
Simon Donaldson.
\newblock {Scalar curvature and projective embeddings, II}.
\newblock {\em The Quarterly Journal of Mathematics}, 56(3):345--356, 2005.

\bibitem{FinSecRing}
S.~Finski.
\newblock {On the metric structure of section ring}.
\newblock {arXiv}:2209.03853, 2022.
\newblock To appear in Ann. Inst. Fourier, volume in memory of Professor Jean-Pierre Demailly.

\bibitem{Lempert}
L{\'a}szl{\'o} Lempert.
\newblock On the {Bergman} kernels of holomorphic vector bundles.
\newblock arXiv:2109.08593, 2021.

\bibitem{Mabuchi}
Toshiki Mabuchi.
\newblock {K-stability of constant scalar curvature polarization}.
\newblock {arXiv}:0812.4093, 2008.

\bibitem{PhongSturm}
D.~H. Phong and J.~Sturm.
\newblock The {Monge--Amp\`ere} operator and geodesics in the space of {K{\"a}hler} potentials.
\newblock {\em Inventiones Mathematicae}, 166(1):125--149, 2006.

\bibitem{RT2007}
Julius Ross and Richard Thomas.
\newblock {A study of the {H}ilbert-{M}umford criterion for the stability of projective varieties}.
\newblock {\em Journal of Algebraic Geometry}, 16:201--255, 2007.

\bibitem{sun-hilb-1}
Jingzhou Sun.
\newblock {On the image of the Hilbert map}.
\newblock {\em Proceedings of the Edinburgh Mathematical Society}, 69(4):1314--1322, 2026.

\bibitem{Tian1990On}
Gang Tian.
\newblock {On a set of polarized {K}\"ahler metrics on algebraic manifolds}.
\newblock {\em Journal of Differential Geometry}, 32(1990):99--130, 1990.

\bibitem{Zelditch2000Szego}
Steve Zelditch.
\newblock {Szeg{\"o} kernels and a theorem of Tian}.
\newblock {\em Internat. Math. Res. Notices}, 1998(6):317--331, 1998.

\end{thebibliography}

\end{document}